\documentclass[10pt,reqno]{amsproc}
\usepackage{fullpage}
\usepackage{mathpreamble}
\usepackage{leansnippets}
\makeatletter
\providecommand{\@dotsep}{4.5}
\renewcommand{\l@section}{\@dottedtocline{1}{0em}{2em}}
\renewcommand{\l@subsection}{\@dottedtocline{2}{2em}{3em}}
\makeatother

\newif\ifshowaudit
\showaudittrue
\definecolor{ManuscriptReview}{RGB}{0,89,84}

\newif\ifshowfixes
\showfixestrue
\definecolor{ManuscriptFix}{RGB}{204,85,0}

\numberwithin{equation}{section}

\title{Discrete sign uncertainty constants and their limits}
\author{Seewoo Lee}
\hypersetup{pdftitle={Discrete sign uncertainty constants and their limits},
  pdfauthor={Seewoo Lee}}
\address{Institute of Mathematics, \'Ecole Polytechnique F\'ed\'erale de Lausanne, 1015 Lausanne, Switzerland}
\email{seewoo.lee@epfl.ch}

\begin{document}
\begin{abstract}
    Gon\c{c}alves, Oliveira e Silva, and Ramos defined sign uncertainty constants on finite cyclic groups of odd order $N=2q+1$. We prove that, for each sign $s\in\{+1,-1\}$, the normalized constants $\rA_s^{\disc}(q)/\sqrt{2q+1}$ converge to the one-dimensional constant $\rA_s(1)$. For the minus sign we obtain the exact value $\rA_-^{\disc}(q)=\lceil\sqrt{2q+1}\rceil$ for every $q\ge3$. The lower bound follows from a finite Fourier summation formula with nonnegative weights, constructed from the polynomial of Bachoc, P\^echer, and Thi\'ery for the Lov\'asz theta number of a power of a cycle graph.
\end{abstract}
\maketitle
\tableofcontents

\section{Introduction}\label{sec:introduction}

For $f\in L^1(\bR^d)$ we use the Fourier transform
\begin{equation}
    \label{eqn:def-fourier}
    \what{f}(y) = \int_{\bR^d} f(x) e^{-2\pi i \langle x, y  \rangle} \dd x.
\end{equation}
Bourgain, Clozel, and Kahane \cite{Bourgain2010} and Cohn and Gon\c{c}alves \cite{CohnGoncalves2019} studied how soon a function and its Fourier transform can have prescribed signs. A real function $h$ is \emph{eventually nonnegative} if $h(x)\ge0$ whenever $\|x\|$ is sufficiently large.
For $s \in \{+1, -1\}$, let $\scA_s(d)$ be the set of continuous functions $f : \bR^d \to \bR$ such that
\begin{enumerate}
    \item $f$ is real-valued and even, and $f, \what{f} \in L^1(\bR^d)$ (so $\what{f}$ is also real-valued and even),
    \item $f$ is eventually nonnegative while $\what{f}(0) \le 0$,
    \item $s\what{f}$ is eventually nonnegative while $s f(0) \le 0$.
\end{enumerate}
Let $r(f)$ be the last sign change radius of $f$:
\begin{equation}
    \label{eqn:rf}
    r(f) := \inf \{r \ge 0 : f(x) \ge 0 \text{ whenever }\|x\| \ge r\}.
\end{equation}
Then the \emph{sign uncertainty principle} says that the sign uncertainty constant
\begin{equation}
    \label{eqn:def-Ad}
    \rA_s(d) := \inf_{f \in \scA_s(d) \backslash \{0\}}\sqrt{r(f) r(s\what{f})}
\end{equation}
is strictly positive for all $d \ge 1$; this is due to Bourgain, Clozel and Kahane \cite[Th\'eor\`eme 3.1]{Bourgain2010} for $s = +1$, and to Cohn and Gon\c{c}alves \cite[Theorem 1.4]{CohnGoncalves2019} for $s = -1$.
We write $\rA_{\pm}(d)$ for $\rA_{\pm1}(d)$, and similarly for $\scA_{\pm}(d)$. Our concern is the case $d=1$. There $\rA_-(1)=1$ \cite[\S1.1]{GoncalvesOliveiraRamos2023}, while the exact value of $\rA_+(1)$ is unknown.

In \cite{GoncalvesOliveiraRamos2023}, Gon\c{c}alves, Oliveira e Silva, and Ramos  proposed several variations of the sign uncertainty principle.
In particular, they considered the following \emph{discrete} version of the sign uncertainty principle for the functions on $\bZ/N\bZ$.
Let $N = N_q = 2q + 1$ be an odd number, and take $\{-q, -q + 1, \dots, 0, \dots, q - 1, q\}$ as a representative set of $\bZ / N\bZ = \bZ / (2q + 1)\bZ$.
For $f : \bZ / N\bZ \to \bC$, its (discrete) Fourier transform $\what{f} : \bZ / N\bZ \to \bC$ is defined as
\begin{equation}
    \label{eqn:dft}
    \what{f}(n) := \frac{1}{\sqrt{N}} \sum_{m \in \bZ/N\bZ} f(m) e^{-2\pi i mn/N}.
\end{equation}
If $f$ is real and even, then so is $\what{f}$.
Define $\scA^{\disc}_s(q)$ as the set of real even functions $f : \bZ / N \bZ \to \bR$ such that
\begin{equation}
    \label{eqn:defAdiscsp}
    s f(0) \le 0, \quad \what{f}(0) \le 0, \quad f(\pm q) \ge 1, \quad s\what{f}(\pm q) \ge 1.
\end{equation}
The discrete analogue of the last sign change radius is
\begin{equation}
    \label{eqn:def-disc-last-sign-change}
    k_s(f) := \min \{k \in \bZ_{\ge 0} : f(n), s\what{f}(n) \ge 0 \text{ for all }k \le |n| \le q\},
\end{equation}
and we can use it to define the discrete sign uncertainty constant:
\begin{equation}
    \label{eqn:def-disc-sup-const}
    \rA_s^{\disc}(q) := \min \{k_s(f) : f \in \scA_s^{\disc}(q)\}.
\end{equation}
We define $\rA_s^{\disc}(q) = +\infty$ when $\scA_s^{\disc}(q)$ is empty.
Based on numerical experiments, they conjectured that the quotient $\rA_s^{\disc}(q) / \sqrt{2q+1}$ converges to the one-dimensional sign uncertainty principle constants $\rA_s(1)$ as $q \to \infty$, for both $s = +1$ and $s = -1$ \cite[Conjecture 3.4]{GoncalvesOliveiraRamos2023}; the same conjecture also predicts that $q \mapsto \rA_s^{\disc}(q)$ is nondecreasing and describes its range.
We prove the convergence:
\begin{theorem}\label{thm:limit}
For each $s\in\{+1,-1\}$,
\begin{equation}\label{eq:limit}
\lim_{q\to\infty}\frac{\rA_s^{\disc}(q)}{\sqrt{2q+1}}=\rA_s(1).
\end{equation}
\end{theorem}

To prove it, we show the following two inequalities separately:
\[
    \limsup_{q \to \infty} \frac{\rA_s^{\disc}(q)}{\sqrt{2q+1}} \le \rA_s(1), \qquad \rA_s(1) \le \liminf_{q \to \infty} \frac{\rA_s^{\disc}(q)}{\sqrt{2q+1}}.
\]
For the upper bound we sample and periodize continuous Fourier eigenfunctions, following an idea of Li \cite{Li2025}. For the lower bound we extend discrete eigenfunctions to step functions on $\bR$ and construct an admissible function as a weak limit in $L^2(\bR)$.

When $s = -1$ and $N = \ell^2$ is a square for odd $\ell \ge 3$, the authors of \cite{GoncalvesOliveiraRamos2023} conjectured that
\[
    \rA_{-}^{\disc}((\ell^2 - 1)/2) = \ell,
\]
and they proved the upper bound ($\rA_{-}^{\disc}((\ell^2 - 1)/2) \le \ell$) from an explicit construction of admissible functions \cite[Proposition 3.6, Conjecture 3.7]{GoncalvesOliveiraRamos2023}\footnote{The bound stated in \cite[Proposition 3.6]{GoncalvesOliveiraRamos2023} for non-square $2q+1$ needs a correction, which does not affect the square case; see Remark~\ref{rem:gor-sine}.}.
We prove that the conjecture is true; in fact, we give a formula for $\rA_{-}^{\disc}(q)$ for all $q \ge 3$.
\begin{theorem}
\label{thm:negdiscexact}
For all $q \ge 3$, we have
\begin{equation}
    \label{eqn:negdiscexact}
    \rA_{-}^{\disc}(q) = \lceil \sqrt{2q+1} \rceil.
\end{equation}
\end{theorem}
This implies that, for $q \ge 3$, the function $q \mapsto \rA_{-}^{\disc}(q)$ is nondecreasing and takes every integer value $k \ge 3$, as predicted in \cite[Conjecture 3.4]{GoncalvesOliveiraRamos2023}. It also implies \cite[Conjecture 3.5]{GoncalvesOliveiraRamos2023}: in fact, $\rA_{-}^{\disc}(\lceil (k-1)^2/2 \rceil) = k$ for every integer $k \ge 4$.
The lower bound in Theorem~\ref{thm:negdiscexact} follows from the following summation formula.

\begin{theorem}\label{thm:summation-neg-one-general}
Let $q \ge 3$ and $\kappa_q := \lceil \sqrt{2q+1}\rceil - 1$.
There exist nonnegative real numbers $a(\kappa_q), a(\kappa_q + 1), \dots, a(q)$ with $a(q) > 0$, such that
\begin{equation}
    f(0) + 2 \sum_{m = \kappa_q}^{q} a(m) f(m) = \what{f}(0) + 2\sum_{m = \kappa_q}^{q} a(m) \what{f}(m) \label{eqn:summation-formula-general}
\end{equation}
for any even function $f : \bZ / (2q + 1) \bZ \to \bR$.
\end{theorem}

The coefficients come from the optimal solution in the computation of the Lov\'asz theta number of a power of a cycle by Bachoc, P\^echer, and Thi\'ery \cite{Bachoc2013}. Their role here is analogous to the positive weights in the summation formula of Cohn and Gon\c{c}alves for $\rA_+(12)$ \cite[Lemma 2.1]{CohnGoncalves2019}.

Most of the results were obtained with the help of AI. They were guided by the author's ideas and gave detailed proofs, which were simplified later during further conversations, and also formalized in Lean. Appendix~\ref{sec:ai} provides detailed summaries of the overall process.

\subsection*{Acknowledgements}

The author was supported by EPFL grant 3029012 and Renaissance Philanthropy's AI for Math fund (Renaissance 534165).

\section{Preliminaries}\label{sec:preliminaries}

\subsection{Discrete Fourier analysis}

Chapter 7 of \cite{SteinShakarchi2003} explains a theory of Fourier analysis on $\bZ/N\bZ$, or more generally, on a finite abelian group.
Here we record some properties of Fourier transform on $\bZ/N\bZ$ that we need.

For complex functions $f, g:\bZ/N\bZ \to \bC$, define their inner product as
\begin{equation}
  \label{eqn:disc-inner-product}
  \langle f, g\rangle = \sum_{m \in \bZ/N\bZ} f(m) \overline{g(m)}
\end{equation}
and we define $L^2$-norm of a function as $\|f\|_2 = \sqrt{\langle f, f \rangle}$.

\begin{proposition}
    \label{prop:dft-basic}
    Let $f, g : \bZ / N\bZ \to \bC$.
    \begin{enumerate}
        \item The Fourier transform preserves the inner product:
        \begin{equation}
            \label{eqn:dft-inner-product}
            \langle \what{f}, \what{g} \rangle = \langle f, g \rangle.
        \end{equation}
        In particular, $\|\what{f}\|_2 = \|f\|_2$ (Plancherel formula).
        \item (Fourier inversion) $\what{\what{f}}(n) = f(-n)$ for all $n$. In particular, $\what{\what{f}} = f$ if $f$ is even.
    \end{enumerate}
\end{proposition}
\begin{proof}
See \cite[Chapter 7, Theorem 1.2]{SteinShakarchi2003}, which gives (2) and the case $f = g$ of (1); the general case of (1) follows by polarization.
Note that the Fourier coefficients there are normalized by the factor $N^{-1}$ instead of $N^{-1/2}$: in our notation they are $a_n = N^{-1/2}\what{f}(n)$.
\end{proof}

\subsection{Sign uncertainty principle}

The following propositions show that we can always restrict our attention to eigenfunctions.
Here and below, an \emph{$s$-eigenfunction} is a function $f$ on $\bR$ or on $\bZ/N\bZ$ with $\what{f} = sf$.

\begin{proposition}[Eigenfunction reduction for continuous sign uncertainty principle; {\cite[Theorem 3]{GoncalvesOliveiraSteinerberger2017}} for $s = +1$, {\cite[Theorem 1.4]{CohnGoncalves2019}} for $s = -1$]
    \label{prop:eigen-reduction-cont}
    Let $s \in \{+1, -1\}$. Then
    \[
        \rA_s(1) = \min \{r(g) : g \in \scA_s(1) \backslash \{0\},\ \what{g} = sg\},
    \]
    and the minimum is attained by a function $g$ with $g(0) = 0$.
\end{proposition}

\begin{proposition}[Eigenfunction reduction for discrete sign uncertainty principle]
    \label{prop:eigen-reduction}
    Let $s\in\{+1,-1\}$, $q\in\bZ_{\ge1}$ and $k\in\bZ_{\ge0}$. The following are equivalent.
    \begin{enumerate}
        \item There exists $f \in \scA_s^{\disc}(q)$ with $k_s(f) \le k$.
        \item There exists a real even $f : \bZ/N\bZ \to \bR$ with $\what{f} = sf$, $sf(0) \le 0$, $f(q) > 0$, and $f(n) \ge 0$ for all $k \le |n| \le q$.
    \end{enumerate}
    In particular, if $\scA_s^{\disc}(q)$ is nonempty, then $\rA_s^{\disc}(q)$ is attained by an $s$-eigenfunction. Replacing $f(\pm q) \ge 1$ and $s\what{f}(\pm q) \ge 1$ in \eqref{eqn:defAdiscsp} by $f(\pm q) > 0$ and $s\what{f}(\pm q) > 0$ does not change $\rA_s^{\disc}(q)$.
\end{proposition}
\begin{proof}
Let $f$ be as in (1), and put $g = (f + s\what{f})/2$. It is real and even, and $\what{g} = (\what{f} + sf)/2 = sg$ by Proposition~\ref{prop:dft-basic}.
Moreover $sg(0) = (sf(0) + \what{f}(0))/2 \le 0$ and $g(q) = (f(q) + s\what{f}(q))/2 \ge 1$, and $g(n) \ge 0$ for $k \le |n| \le q$ because both $f(n)$ and $s\what{f}(n)$ are nonnegative in the range.
Conversely, if $f$ satisfies (2), then the normalization $g = f / f(q)$ is in $\scA_s^{\disc}(q)$ and $k_s(g) = k_s(f)$.
\end{proof}

The following regularity result will be used in the proof of Proposition~\ref{prop:lim-upperbound}.

\begin{proposition}
    \label{prop:strict-sup}
    For $s\in\{+1,-1\}$ and $R>\rA_s(1)$ there exists a continuous real even function $h$
    with $|h(x)| = O((1 + x^2)^{-1})$ such that
    \[
    \what{h} = s\cdot h, \quad s \cdot h(0) < 0, \quad h(x) > 0\quad\text{for all}\quad |x| \ge R.
    \]
\end{proposition}
\begin{proof}
For $s=+1$, \cite[\S2.2, Lemma 4 and (2.14)]{GoncalvesOliveiraRamos2021}
gives a real even Schwartz function $h_0$ with $\what{h}_0=h_0$, $h_0(0)<0$, $r(h_0)<R$, and $h_0(x) \ge 0$ for all $|x| \ge R$.
Now, we can add a small Gaussian and take $h(x) = h_0(x) + \epsilon e^{-\pi x^2}$ with $\epsilon = -h_0(0)/2$, which still satisfies $\what{h} = h$ and $h(0) = h_0(0)/2 < 0$, but is also strictly positive for $|x| \ge R$.

For $s = -1$, we have $\rA_{-}(1) \ge 1$ \cite[\S1.1]{GoncalvesOliveiraRamos2023} so $R > 1$.
We will perturb the optimal function
\[
g(x) = \left(\frac{\sin\pi x}{\pi x}\right)^2 - \max \{1 - |x|, 0\} = \what{G}(x) - G(x), \quad G(x) = \max\{1 - |x|, 0\}
\]
to construct $h$.
Choose $0 < a \le \min\{R - 1, 1/10\}$, and let
\[
h_1(x) = g(x - a) + g(x + a) + (4 + 2\cos(2\pi ax)) g(x)
\]
which satisfies $\what{h}_1 = -h_1$, $h_1(0) = g(-a) + g(a) + 6g(0) = 2g(a) > 0$ (because $\sin y/y > 1 - y^2/6 > 0$ for $y = \pi a \in (0, 1)$, so that $g(a) > (1 - \pi^2 a^2/6)^2 - (1 - a) > a(1 - \pi^2 a/2) > 0$), and $h_1(x) \ge 0$ for $|x| \ge 1+a$ (because then $|x|, |x \pm a| \ge 1$), in particular for $|x| \ge R$.
Now, define
\[
h(x) = h_1(x) + g(a) h_2(x), \quad h_2(x) = e^{-\pi x^2/4} - 2e^{-4\pi x^2}.
\]
From $\what{h}_2 = -h_2$ and $h_2(0) = -1$, we have $\what{h} = -h$ and $h(0) = h_1(0) + g(a) h_2(0) = g(a) > 0$.
Also, we have $e^{\frac{15}{4}\pi x^2} > 2$ for $|x| \ge 1$, and this implies $h_2(x) > 0$ and hence $h(x) > 0$ for $|x| \ge R$.
The decaying condition holds for $h_1$ and $h_2$, hence for $h$.
\end{proof}

\section{Limit of discrete sign uncertainty principle}

In this section, we prove Theorem~\ref{thm:limit}.

\subsection{Upper bound and discretization}

First, we prove the upper bound:
\begin{proposition}
    \label{prop:lim-upperbound}
    For $s \in \{+1,-1\}$, we have
    \begin{equation}
        \label{eqn:lim-upperbound}
        \limsup_{q \to \infty} \frac{\rA_{s}^{\disc}(q)}{\sqrt{2q + 1}} \le \rA_s(1).
    \end{equation}
\end{proposition}
The main idea is to \emph{discretize} a function $h : \bR \to \bR$ to a function $D_N h : \bZ/N\bZ \to \bR$, which we define as
\begin{equation}
    \label{eqn:def-discretization}
    (D_N h)(n) = \sum_{j \in \bZ} h\left(\frac{n + jN}{\sqrt{N}}\right).
\end{equation}

\begin{proposition}
    \label{prop:discretize-fourier-equiv}
    Let $h : \bR \to \bC$ be a continuous function such that $|h(x)| + |\what{h}(x)| \le C / (1 + x^2)$ for some $C > 0$.
    The discretization map $D_N$ is Fourier-equivariant, i.e.
    \begin{equation}
        \label{eqn:discretize-fourier-equiv}
        \what{D_N h} = D_N \what{h}.
    \end{equation}
\end{proposition}
\begin{proof}
    For $n \in \bZ$, define $g_n : \bR \to \bC$ by
    \begin{equation}
        g_n(x)=\frac1{\sqrt N}h\!\left(\frac{x}{\sqrt N}\right)e^{-2\pi i nx/N}.
    \end{equation}
    By the Poisson summation formula \cite[\S3.2.3, Theorem~3.2.8]{Grafakos2014}, we have
    \begin{equation}
        \label{eqn:g-poisson}
        \sum_{k \in \bZ} g_n(k) = \sum_{k \in \bZ} \what{g}_n(k).
    \end{equation}
    The left hand side of \eqref{eqn:g-poisson} is
    \begin{align*}
        \sum_{k \in \bZ} g_n(k) &= \frac{1}{\sqrt{N}} \sum_{k \in \bZ} h\left(\frac{k}{\sqrt{N}}\right) e^{-2 \pi i n k / N} \\
        &= \frac{1}{\sqrt{N}} \sum_{m=0}^{N-1} \sum_{j \in \bZ} h\left(\frac{m + jN}{\sqrt{N}}\right) e^{-2\pi i n(m + jN)/N} \\
        &= \frac{1}{\sqrt{N}} \sum_{m=0}^{N-1} e^{-2\pi i nm/N} \sum_{j \in \bZ} h\left(\frac{m + jN}{\sqrt{N}}\right) \\
        &= \frac{1}{\sqrt{N}} \sum_{m=0}^{N-1} e^{-2\pi i nm/N} D_N h(m) \\
        &= (\what{D_N h})(n).
    \end{align*}
    The Fourier transform of $g_n$ is
    \begin{align*}
        \what{g}_n(y) = \int_{\bR} \frac{1}{\sqrt{N}} h\left(\frac{x}{\sqrt{N}}\right) e^{-2\pi i n x/N} e^{-2\pi i xy} \dd x = \int_{\bR} h(t) e^{-2\pi it (n + Ny)/\sqrt{N}} \dd t = \what{h}\left(\frac{n + yN}{\sqrt{N}}\right)
    \end{align*}
    and summing over $y = k \in \bZ$ gives
    \begin{align*}
        \sum_{k \in \bZ} \what{g}_n(k) = \sum_{k \in \bZ} \what{h} \left(\frac{n + kN}{\sqrt{N}}\right) = (D_N \what{h})(n)
    \end{align*}
    which coincides with the right hand side of \eqref{eqn:g-poisson}.
    This proves \eqref{eqn:discretize-fourier-equiv}.
\end{proof}

\begin{lemma}
    \label{lem:discretize-error-decay}
    Let $\phi : \bR \to \bR$ be a function such that $|\phi(x)| \le C / (1 + x^2)$ for some $C > 0$.
    Then there exists an absolute constant $A > 0$ such that, for all $|n| \le q$, we have
    \begin{equation}
        \label{eqn:discretize-error-decay}
        \left\lvert D_N \phi(n) - \phi\left(\frac{n}{\sqrt{N}}\right)\right\rvert \le \frac{AC}{N}
    \end{equation}
\end{lemma}
\begin{proof}
    From $|n| \le q < N/2$, we have
    \[
    |n + jN| \ge |j| N - |n| \ge \left(|j| - \frac{1}{2}\right)N
    \]
    for all $j \in \bZ$.
    Then we can estimate the left hand side of \eqref{eqn:discretize-error-decay} as
    \begin{align*}
        \left\lvert D_N \phi(n) - \phi\left(\frac{n}{\sqrt{N}}\right)\right\rvert \le \sum_{j \ne 0} \left\lvert \phi\left(\frac{n + jN}{\sqrt{N}}\right)\right\rvert \le C \sum_{j \ne 0} \frac{1}{1 + \frac{(n+ jN)^2}{N}} \le \frac{C}{N} \sum_{j \ne 0} \frac{1}{\left(|j| - \frac{1}{2}\right)^2}
    \end{align*}
    and we can take $A = \sum_{j \ne 0} (|j| - 1/2)^{-2}$.
\end{proof}

\begin{proof}[Proof of Proposition~\ref{prop:lim-upperbound}]
    Fix $R > \rA_s(1)$ and take $h$ from Proposition~\ref{prop:strict-sup}.
    For $f_N = D_N h$, Proposition~\ref{prop:discretize-fourier-equiv} gives $\what{f}_N = sf_N$.
    Also, Lemma~\ref{lem:discretize-error-decay} at $n = 0$ gives $f_N(0) = h(0) + O_h(N^{-1})$, so $s h(0) < 0$ implies $s f_N(0) < 0$ for sufficiently large $N$.

    Next, we will show that $f_N(n) > 0$ for $R \sqrt{N} \le |n| \le q$ (for sufficiently large $N$).
    Since $f_N$ is even, we may assume $n > 0$. By \eqref{eqn:def-discretization}, it is enough to show that $|n + jN| \ge R \sqrt{N}$.
    When $j \ge 0$, we have $|n + jN| = n + jN \ge n \ge R\sqrt{N}$. When $j \le -1$, $n + jN \le n - N < 0$ and
    \[|n + jN| = -n + (-j)N \ge - \frac{N-1}{2} + N = \frac{N+1}{2} \ge R\sqrt{N}\]
    where the last inequality holds for sufficiently large $N$.
    Hence $f_N(n) > 0$ for $R\sqrt{N} \le |n| \le q$, which includes $n = q$ for sufficiently large $N$, and combined with Proposition~\ref{prop:eigen-reduction}, we get
    \[
        \rA_s^{\disc}(q) \le k_s(f_N) \le \lceil R \sqrt{N} \rceil.
    \]
    Dividing both sides by $\sqrt{N}$, taking the upper limit, and letting $R\downarrow\rA_s(1)$ proves the assertion.
\end{proof}

\subsection{Lower bound and continuous approximation}

Now, we are going to prove the following lower bound:
\begin{proposition}
    \label{prop:lim-lowerbound}
    For $s \in \{+1,-1\}$, we have
    \begin{equation}
        \label{eqn:lim-lowerbound}
        \rA_s(1) \le \liminf_{q \to \infty} \frac{\rA_{s}^{\disc}(q)}{\sqrt{2q + 1}}.
    \end{equation}
\end{proposition}
Combining Propositions~\ref{prop:lim-upperbound} and~\ref{prop:lim-lowerbound} proves Theorem~\ref{thm:limit}.

The main idea of the proof of Proposition~\ref{prop:lim-lowerbound} is to consider the ``inverse'' of the discretization map \eqref{eqn:def-discretization}.
For $f : \bZ/N\bZ \to \bC$, define
\begin{equation}
    \label{eqn:def-step-function}
    (S_N f)(x) = \sum_{-q \le m \le q} f(m) \mathbf{1}_{((m-1/2)/\sqrt{N}, (m+1/2)/\sqrt{N})}(x) = \sum_{-q \le m \le q} f(m) \mathbf{1}_{I_{N,m}}(x).
\end{equation}
Here $I_{N,m} = ((m-1/2)/\sqrt{N}, (m+1/2)/\sqrt{N})$ is the open interval of length $1/\sqrt{N}$ centered at $m/\sqrt{N}$.
It is a ``continuous'' approximation of $f$ by step functions.
We will construct a continuous admissible function in $\scA_s(1)$ as the representative of a weak limit of these step functions in $L^2(\bR)$.

$S_N$ satisfies the following properties.
\begin{lemma}
    \label{lem:step-function-properties}
    \begin{enumerate}
        \item If $f$ is an even function, then so is $S_N f$.
        \item $S_N f$ is compactly supported on the interval $I_N = [-\sqrt{N}/2, \sqrt{N}/2]$.
        \item We have
        \begin{equation}
            \label{eqn:step-function-l1-norm}
            \|S_N f\|_1 = \int_{\bR} |(S_N f)(x)| \dd x = \frac{1}{\sqrt{N}} \sum_{m \in \bZ/N\bZ} |f(m)|.
        \end{equation}
        \item We have
        \begin{equation}
            \label{eqn:step-function-integral}
            \int_{\bR} (S_N f)(x) \dd x = \frac{1}{\sqrt{N}} \sum_{m \in \bZ/N\bZ} f(m) = \what{f}(0)
        \end{equation}
        \item The $L^2$-norm of $S_N f$ satisfies
        \begin{equation}
            \label{eqn:step-function-l2-norm}
            \|S_N f\|_2^2 = \frac{1}{\sqrt{N}} \sum_{m \in \bZ/N\bZ}|f(m)|^2
        \end{equation}
        \item The Fourier transform of $S_N f$ is
        \begin{equation}
            \label{eqn:step-function-fourier}
            \what{S_N f}(y) = \frac{1}{\sqrt{N}}\frac{\sin(\pi y /\sqrt{N})}{\pi y / \sqrt{N}} \sum_{m=-q}^{q} f(m) e^{-2\pi i my/\sqrt{N}}.
        \end{equation}
        In particular, when $n \in \bZ$, we have
        \begin{equation}
            \label{eqn:step-function-fourier-node}
            \what{S_N f}\left(\frac{n}{\sqrt{N}}\right) = \frac{\sin(\pi n / N)}{\pi n / N} \what{f}(n)
        \end{equation}
        \item We have
        \begin{equation}
            \label{eqn:disc-comp-step}
            (D_N S_N f)(n) = f(n).
        \end{equation}
    \end{enumerate}
\end{lemma}
\begin{proof}
    (1)--(5) easily follow from the definition of $S_N$.
    For the Fourier transform, we can compute that of indicator functions on $I_{N,m}$ as
    \[
        \int_{I_{N,m}} e^{-2\pi ixy}\,\dd x =\frac{e^{-2\pi i my/\sqrt N}}{\sqrt N} \frac{\sin(\pi y/\sqrt N)}{\pi y/\sqrt N},
    \]
    where the last factor is $1$ when $y = 0$.
    Summing over $-q \le m \le q$ with weights $f(m)$ gives \eqref{eqn:step-function-fourier} and \eqref{eqn:step-function-fourier-node}.
    For (7), when $-q \le m, n \le q$, we can easily check that $\mathbf{1}_{I_{N,m}}((n + jN) / \sqrt{N}) = 1$ if and only if $j = 0$ and $m = n$, hence only the term with $j = 0$ and $m = n$ contributes to $(D_N S_N f)(n)$, and we get \eqref{eqn:disc-comp-step}.
\end{proof}

\begin{definition}
    \label{def:good}
    We call $\phi : \bR \to \bR$ a \emph{good} function if the following conditions hold:
    \begin{enumerate}
        \item $\phi$ is integrable, real and even (so is $\what{\phi}$).
        \item (Decay) there exists a constant $C = C_\phi > 0$ such that $|\phi(x)| \le C(1 + x^2)^{-1}$ for all $x \in \bR$, and same for $\what{\phi}$.
        \item (Lipschitz) $\phi$ is a Lipschitz function, i.e. there exists a constant $K = K_\phi > 0$ such that $|\phi(x) - \phi(y)| \le K |x-y|$ for all $x, y \in \bR$, and same for $\what{\phi}$.
    \end{enumerate}
\end{definition}

\begin{lemma}
    \label{lem:schwartz-good}
    If $\phi$ is a compactly supported real and even smooth function on $\bR$, then it is a good function.
\end{lemma}
\begin{proof}
    Integrability and decaying conditions are clear since $\phi$ and $\what{\phi}$ are Schwartz.
    $\phi$ is a Lipschitz function since $\phi'$ is bounded, so it is enough to show that $\what{\phi}$ is Lipschitz.
    Since $\phi$ is even,
    \[
    \what{\phi}(y) = \int_{\bR} \phi(x) e^{-2\pi i xy} \dd x = \int_{\bR} \phi(x) \cos(2\pi x y) \dd x,
    \]
    and for any $y_1, y_2 \in \bR$, we have
    \[
    |\what{\phi}(y_1) - \what{\phi}(y_2)| \le \int_{\bR} |\phi(x)| |\cos(2\pi xy_1) - \cos(2\pi x y_2)| \dd x \le |y_1 - y_2| \cdot \left(2\pi \int_{\bR}|x\phi(x)| \dd x\right),
    \]
    and the integral on the right hand side converges since $\phi$ is compactly supported.
    Hence $\what{\phi}$ is Lipschitz.
\end{proof}

\begin{lemma}
    \label{lem:step-lipschitz-error}    
    Let $\phi : \bR \to \bR$ be a $K$-Lipschitz function, i.e. $|\phi(x) - \phi(y)| \le K|x - y|$ for all $x, y \in \bR$.
    For $f : \bZ/N\bZ \to \bR$, we have
    \begin{equation}
        \label{eqn:step-lipschitz-error}    
        \left\lvert \int_{\bR} (S_N f)(x) \phi(x) \dd x - \frac{1}{\sqrt{N}}\sum_{-q \le m \le q} f(m)\phi\left(\frac{m}{\sqrt{N}}\right)\right\rvert \le \frac{K}{4\sqrt{N}} \|S_N f\|_1
    \end{equation}
\end{lemma}
\begin{proof}
    On each $I_{N,m}$, error can be bounded via Lipschitzness as
    \[
        \int_{I_{N,m}}\left|\phi(x)-\phi(m/\sqrt N)\right|\,\dd x \le K\int_{-1/(2\sqrt N)}^{1/(2\sqrt N)}|t|\,\dd t=\frac{K}{4N}
    \]
    and summing over $-q \le m \le q$ with weights $|f(m)|$ implies \eqref{eqn:step-lipschitz-error}.
\end{proof}

The following proposition shows that $S_N f$ are approximately $s$-eigenfunctions as $N \to \infty$.
\begin{proposition}
    \label{prop:step-weak-approx-eigenvector}
    Let $\phi$ be a good function and $f : \bZ / N\bZ \to \bR$ be an even function satisfying $\what{f} = s\cdot f$.
    Let $C_1, K_1$ (resp. $C_2, K_2$) be decay constant and Lipschitz constant of $\phi$ (resp. $\what{\phi}$).
    Then
    \begin{equation}
        \label{eqn:step-weak-approx-eigenvector}
        \left\lvert \int_\bR (S_N f)(x) \what{\phi}(x) \dd x - s \int_{\bR} (S_N f)(x) \phi(x) \dd x \right\rvert \le \left(\frac{A(C_1 + C_2)}{N} + \frac{K_1 + K_2}{4\sqrt{N}}\right) \|S_N f\|_1.
    \end{equation}
\end{proposition}
\begin{proof}
    We split the error into four terms
    \begin{align*}
        &\left\vert\int_\bR (S_N f)(x) \what{\phi}(x) \dd x - s \int_{\bR} (S_N f)(x) \phi(x) \dd x \right\vert\\
        &\le \left\vert \int_{\bR} (S_N f)(x) \what{\phi}(x) \dd x - \frac{1}{\sqrt{N}} \sum_{-q \le m \le q} f(m) \what{\phi}\left(\frac{m}{\sqrt{N}}\right) \right\vert \\
        &\quad+ \left\vert\frac{1}{\sqrt{N}} \sum_{-q \le m \le q} f(m) \what{\phi}\left(\frac{m}{\sqrt{N}}\right) - \frac{s}{\sqrt{N}} \sum_{-q \le m \le q} f(m) D_N\phi (m)\right\vert \\
        &\quad + \left\vert\frac{s}{\sqrt{N}} \sum_{m \in \bZ/N\bZ} f(m) D_N\phi (m) - \frac{s}{\sqrt{N}} \sum_{-q \le m \le q} f(m) \phi\left(\frac{m}{\sqrt{N}}\right)\right\vert \\
        &\quad + \left\vert\frac{s}{\sqrt{N}} \sum_{-q \le m \le q} f(m) \phi\left(\frac{m}{\sqrt{N}}\right) - s \int_{\bR} (S_N f)(x) \phi(x) \dd x \right\vert.
    \end{align*}
    By Lemma~\ref{lem:step-lipschitz-error}, the first and fourth errors can be bounded from above by $\frac{K_2}{4\sqrt{N}} \|S_N f\|_1$ and $\frac{K_1}{4\sqrt{N}} \|S_N f\|_1$ respectively.
    The third error can be bounded by using Lemma~\ref{lem:discretize-error-decay} as
    \begin{align*}
        &\left\vert\frac{s}{\sqrt{N}} \sum_{m \in \bZ/N\bZ} f(m) D_N\phi (m) - \frac{s}{\sqrt{N}} \sum_{-q \le m \le q} f(m) \phi\left(\frac{m}{\sqrt{N}}\right)\right\vert \\
        &\le \frac{1}{\sqrt{N}} \sum_{-q\le m \le q} |f(m)| \left\vert D_N\phi(m) - \phi\left(\frac{m}{\sqrt{N}}\right)\right\vert 
        \le \frac{AC_1}{N} \|S_N f\|_1.
    \end{align*}
    At last, Proposition~\ref{prop:dft-basic} and Proposition~\ref{prop:discretize-fourier-equiv} (applied to $\phi$) imply
    \[
        \sum_{-q \le m \le q} f(m) D_N\what{\phi}(m) = \langle f, \what{D_N \phi}\rangle = s\langle \what{f}, \what{D_N \phi}\rangle = s\langle f, D_N \phi \rangle = s \sum_{-q \le m \le q} f(m) D_N \phi(m)
    \]
    and substitute the second sum of the second error with above identity, and apply Lemma~\ref{lem:discretize-error-decay} again to bound the error by $\frac{AC_2}{N}\|S_N f\|_1$.
    Summing all four gives \eqref{eqn:step-weak-approx-eigenvector}.
\end{proof}

Now we are ready to prove Proposition~\ref{prop:lim-lowerbound}.
\begin{proof}[Proof of Proposition~\ref{prop:lim-lowerbound}]
    For $R > \liminf_{q \to \infty} \rA_s^{\disc}(q) / \sqrt{2q + 1}$, choose a sequence $q_j \to \infty$, $N_j = 2q_j + 1$, and $s$-eigenfunctions $f_j \in \scA_s^{\disc}(q_j)$ with $k_s(f_j) \le R\sqrt{N_j}$ (Proposition~\ref{prop:eigen-reduction}).
    Rescale each $f_j$ by a positive constant so that $F_j=S_{N_j}f_j$ has $\|F_j\|_1=1$. The eigenfunction identity and the sign conditions persist under this rescaling.
    By \eqref{eqn:step-function-l1-norm},
    \[
        |f_j(n)|=|\what f_j(n)|\le N_j^{-1/2}\sum_{-q_j\le m \le q_j}|f_j(m)|=1,
    \]
    and consequently $\|F_j\|_2^2 \le \|F_j\|_\infty \|F_j\|_1 \le 1$.
    By the Banach--Alaoglu theorem, there exists a subsequence of $F_j$ that converges weakly in $L^2(\bR)$, and we denote its limit by $F_0$.
    Since each $F_j$ is real and even, so is $F_0$. Moreover, $F_0$ is integrable: for $T > 0$, testing the weak convergence against $\operatorname{sgn}(F_0)\mathbf{1}_{[-T,T]} \in L^2(\bR)$ gives $\int_{-T}^{T} |F_0(x)| \dd x = \lim_{j \to \infty} \int_{-T}^{T} F_j(x) \operatorname{sgn}(F_0)(x) \dd x \le \lim_{j \to \infty} \|F_j\|_1 \le 1$, and letting $T \to \infty$ yields $\|F_0\|_1 \le 1$.

    Set $F = s\what{F}_0$, which is a continuous real even function.
    For each real and even function $\phi \in C_c^\infty(\bR)$, Proposition~\ref{prop:step-weak-approx-eigenvector} and weak convergence give
    \[
    \int_\bR F_0(x) \what{\phi}(x) \dd x = s \int_\bR F_0(x) \phi(x) \dd x,
    \]
    and the same identity holds for odd test functions by parity (where both $F_0 \phi$ and $F_0 \what{\phi}$ become odd).
    Thus
    \[
        \int_\bR (F - F_0)(x) \phi(x) \dd x = s\int_\bR \what{F}_0(x)\phi(x) \dd x - \int_\bR F_0(x) \phi(x) \dd x = s\int_\bR F_0(x)\what{\phi}(x) \dd x - \int_\bR F_0(x) \phi(x) \dd x = 0
    \]
    for any test function $\phi \in C_c^\infty(\bR)$, which implies $F = F_0$ almost everywhere.
    In particular, $F$ is integrable and $\what{F} = \what{F}_0 = sF$ pointwise.

    If $T>R+1$, every interval $I_{N_j,m}$ meeting $\{|x|>T\}$ has $|m|\ge k_s(f_j)$
    for all sufficiently large $j$. Hence $F_j\ge0$ there and
    \[
        \int_{-T}^T F_j(x) \dd x \le \int_{\bR} F_j(x) \dd x = \widehat{f}_j(0) \le 0.
    \]
    Test weak convergence against $\mathbf1_{[-T,T]}$, then let $T\to\infty$.
    This gives $sF(0)=\int_{\bR} F_0(x) \dd x\le0$. Every bounded interval with closure in
    $\{|x|>R\}$ likewise has nonnegative integral against $F_j$ eventually.
    Passing to the weak limit and using continuity gives $F(x)\ge0$ for $|x|\ge R$.

    It remains to show that $F\ne 0$.
    Suppose that $F_0 = 0$ almost everywhere.
    Fix $I = [-T, T]$ with $T > R + 1$, then
    \[
        0\le\int_{I^c}|F_j(x)| \dd x = \int_{I^c}F_j(x) \dd x \le -\int_I F_j(x) \dd x \to 0,
    \]
    so $\int_I |F_j(x)| \dd x \to 1$.
    Now, let $[u]_j$ be the nearest multiple of $1/\sqrt{N_j}$ to $u$.
    For almost every fixed $x \in I$, the discrete Fourier identity gives
    \[
        sF_j(x) = \int_{\bR}  F_j(y) e^{-2\pi i [x]_j [y]_j} \dd y = \int_I F_j(y) e^{-2\pi i xy} \dd y + o(1) \to 0.
    \]
    Indeed, the first equality follows by the definition \eqref{eqn:def-step-function} and $\what{f}_j = sf_j$.
    Restricting the integral to $I$ changes it by at most $\int_{I^c}|F_j(y)|\,\dd y\to0$.
    On $I\times I$ we have $[x]_j[y]_j-xy=O_T(N_j^{-1/2})$, so replacing the exponential by $e^{-2\pi ixy}$ contributes $O_T(N_j^{-1/2})$ because $\|F_j\|_1=1$.
    The last integral tends to zero by weak convergence (here $x$ is fixed).
    Hence $F_j(x) \to 0$ almost everywhere on $I$, and dominated convergence gives $\int_I |F_j(x)| \dd x \to 0$, contradicting $\int_I |F_j(x)| \dd x \to 1$.

    Thus $F\in\scA_s(1)\setminus\{0\}$ and $\widehat F=sF$, so $\rA_s(1)\le r(F)\le R$. Since $R$ was arbitrary above the lower limit, this proves \eqref{eqn:lim-lowerbound}.
\end{proof}

\section{Discrete summation formula and exact uncertainty principle constants}
\label{sec:discrete-summation-formula}

In this section, we will prove Theorem~\ref{thm:negdiscexact}.
Gon\c{c}alves, Oliveira e Silva, and Ramos proved the upper bound for square $N$ in \cite[Proposition 3.6]{GoncalvesOliveiraRamos2023}. We use a discrete tent function for every $q\ge3$. Remark~\ref{rem:gor-sine} explains the correction to the nonsquare bound in that proposition.
\begin{proposition}
    \label{prop:neg-upper}
    For $q\ge3$ we have $\rA_-^{\disc}(q)\le\lceil\sqrt{2q+1}\rceil$.
\end{proposition}
\begin{proof}
    Let $N = 2q+1$ and $\ell = \lceil \sqrt{N} \rceil$.
    From $q \ge 3$, we have $N \le q^2$ and $\ell \le q$.
    Put $G(x) = \max\{1 - |x|, 0\}$ and $f_0(n) = \ell G(n/\ell) = \max\{\ell - |n|, 0\}$.
    Its Fourier transform is
    \[
    \what{f}_0(n) = \frac{1}{\sqrt{N}} \sum_{-\ell \le m \le \ell} (\ell - |m|)e^{-2\pi i mn/N} = \frac{1}{\sqrt{N}} \left\lvert \sum_{j=0}^{\ell - 1} e^{2\pi i j n / N} \right\rvert^2 \ge 0
    \]
    where $\what{f}_0(n) = 0$ only if $N \mid \ell n$.
    The second equality can be proved by expanding the square as $\sum_{0 \le a, b \le \ell - 1} e^{2\pi i (a - b)n/N}$ and rearranging the sum by the value of $m = a - b$.

    Let $f = \what{f}_0 - f_0$.
    It is real, even, and $\what{f} = -f$.
    At zero, $f(0) = \what{f}_0(0) - f_0(0) = \ell^2 / \sqrt{N} - \ell \ge 0$.
    Since $f_0(n) = 0$ for $\ell \le |n| \le q$, $f(n) = \what{f}_0(n) \ge 0$ on the range.
    Finally, $\what{f}_0(q) > 0$ since $\gcd(q, N) = 1$ and $0 < \ell < N$, which implies $N \nmid \ell q$.
    By Proposition~\ref{prop:eigen-reduction}, we get $\rA_{-}^{\disc}(q) \le \ell$.
\end{proof}

\begin{remark}
    \label{rem:gor-sine}
    In \cite[Proposition 3.6]{GoncalvesOliveiraRamos2023} the upper bound comes from a discrete version of $H - \what{H}$, where $H(x) = \sin(2\pi|x|)\mathbf{1}_{[-1,1]}(x)$.
    More precisely, they take $f_0(n) = \sin(2\pi|n|/\ell)\mathbf{1}_{[-\ell,\ell]}(n)$ and $f = f_0 - \what{f}_0$.
    However, the last step of the proof in loc. cit. replaces the correct cutoff $\max\{\ell, \lceil N/\ell \rceil\} = \ell$ by the geometric mean $\sqrt{\lceil N/\ell\rceil \ell}$, which yields an incorrect bound (for example, the bound would imply  $\rA_{-}^{\disc}(19) \le 6$, while the correct value is $\rA_{-}^{\disc}(19) = 7$).
\end{remark}

We turn to the lower bound.
Throughout the rest of this section let
\begin{equation}
    \label{eqn:kappa}
    \kappa = \kappa_q = \lceil\sqrt{N}\rceil - 1 = \lceil\sqrt{2q+1}\rceil - 1.
\end{equation}
Note that $q \ge 3$ implies $\kappa^2 < N$ and $\kappa \ge 2$.
Let $g = \gcd(N, \kappa)$ and write $N = gN_0$, $\kappa = g\kappa_0$ and $r = (g - 1)/2$.
Since $N$ is odd, so are $g$ and $N_0$.
Moreover, $\gcd(N_0, \kappa_0) = 1$ and $\kappa^2 < N$ gives $2\kappa_0\le \kappa\kappa_0 < N_0$.
Fix $t \in \bZ$ such that
\begin{equation}
    \label{eqn:t-mod-inv}
    t\kappa_0 \equiv -1 \pmod{N_0}.
\end{equation}

We will use the polynomial of Bachoc, P\^{e}cher and Thi\'ery \cite{Bachoc2013} to construct coefficients of the summation formula for Theorem~\ref{thm:summation-neg-one-general} (see Remark~\ref{rem:theta-number}).
Put $\theta_j = -2\pi t j /N_0$ for $j \in \bZ$.
For the pair $(N_0, \kappa_0)$, let
\begin{equation}
    \label{eqn:BPT-Lpoly}
    L(x) = \prod_{j=1}^{\kappa_0 - 1} \frac{x - \cos\theta_j}{1 - \cos\theta_j},
\end{equation}
which is the Lagrange polynomial associated to $\cos\theta_j$ for $0 \le j \le \kappa_0 - 1$, where $L(\cos\theta_0) = L(1) = 1$ and $L(\cos\theta_j) = 0$ for $1 \le j \le \kappa_0 - 1$.
We define $L(x) = 1$ when $\kappa_0 = 1$.
The denominators are positive since $t$ is invertible modulo $N_0$ and $0 < j < N_0$.
By the proof of \cite[Lemma 3.6]{Bachoc2013}, the roots of $L(x)$, $\cos \theta_j$ for $1 \le j < \kappa_0$, are the numbers $\cos(2\pi\lfloor jN_0 / \kappa_0 \rfloor / N_0)$ in another order.
It is the polynomial $L_0$ of \cite[eq. (9)]{Bachoc2013} for $(k, d) = (N_0, \kappa_0)$.

\begin{lemma}
    \label{lem:bpt-polynomial}
    The polynomial $L$ has the following properties.
    \begin{enumerate}
        \item $L(\cos\theta_k)=0$ for $1\le|k|<\kappa_0$.
        \item $L(\cos(2\pi j/N_0))\ge0$ for every $j\in\bZ$, and $L(\cos\theta_k)>0$ for
        $\kappa_0\le k<N_0/2$.
        \item $L(\cos\theta)=\sum_{|m|<\kappa_0}\mu_me^{im\theta}$ for some real numbers
        $\mu_m\ge0$.
    \end{enumerate}
\end{lemma}

\begin{proof}
    For $\kappa_0=1$ there is nothing to prove, so let $\kappa_0\ge2$.
    (1) is immediate since cosine is even.
    The first part of (2) is \cite[Lemma 3.5, eq. (14)]{Bachoc2013}, because every $\cos(2\pi j /N_0)$ equals $\cos(2\pi j'/N_0)$ for some $0 \le j' < N_0 / 2$.
    For the second part, $\cos\theta_k=\cos\theta_j$ means
    $tk\equiv\pm tj$, hence $k\equiv\pm j\pmod{N_0}$, which is impossible for
    $\kappa_0\le k<N_0/2$ and $1\le j<\kappa_0$. So $\cos\theta_k$ is not a root of $L$, and
    $L(\cos\theta_k)>0$. For (3), expand $L=\sum_{m=0}^{\kappa_0-1}\lambda_mT_m$ in the Chebyshev
    polynomials, $T_m(\cos\theta)=\cos(m\theta)$. Then $\lambda_m\ge0$ by
    \cite[(11) and Lemma~3.7]{Bachoc2013}, and (3) holds with $\mu_0=\lambda_0$ and
    $\mu_{\pm m}=\lambda_m/2$ for $1\le m<\kappa_0$.
\end{proof}

Let $A=\cos(\pi/N_0)$ and $B=\cos(\pi/N)$, and define the trigonometric polynomials
\[
    U(\theta)=2(1+B\cos\theta)\,L(\cos\theta),\qquad
    R(\theta)=\Bigl(A-\cos\Bigl(\theta+\frac{\pi}{N_0}\Bigr)\Bigr)L(\cos\theta).
\]
Define $b:\bZ/N\bZ\to\bR$ by
\begin{equation}
    \label{eqn:b-general}
    b(n) = \mathbf{1}_{g\mid n}\,U(\theta_{n/g}) +\mathbf{1}_{g\mid n-r}\,R(\theta_{(n-r)/g}) +\mathbf{1}_{g\mid n+r}\,R(\theta_{-(n+r)/g}),
\end{equation}
and let $a=b+\widehat b$.
For $g>1$ the three terms are supported on the distinct classes $0$, $r$ and $-r$ modulo $g$, and the endpoint $q=r+g(N_0-1)/2$ lies in the class of $r$.
The Fourier transform of each term of \eqref{eqn:b-general} can be computed by the following lemma.
\begin{lemma}
    \label{lem:class-lift}
    Let $u\in\bZ$, let $F(\theta)=\sum_{|m|\le M}c_me^{im\theta}$ be a trigonometric
    polynomial, and let $v:\bZ/N\bZ\to\bC$ be given by
    $v(n)=\mathbf1_{g\mid n-u}\,F(\theta_{(n-u)/g})$. Then
    \[
     \widehat v(n)=\frac{N_0}{\sqrt N}\,e^{-2\pi iun/N}
       \sum_{\substack{|m|\le M\\ N_0\mid mt+n}}c_m .
    \]
\end{lemma}
\begin{proof}
By linearity we may assume that $F(\theta)=e^{im\theta}$.
$v(n) \ne 0$ only if $n \equiv u \pmod{g}$, so
\begin{align*}
    \what{v}(n) &= \frac{1}{\sqrt{N}} \sum_{k=0}^{N_0-1} v(u+gk) e^{-2\pi i (u+gk)n/N} = \frac{1}{\sqrt{N}} \sum_{k=0}^{N_0-1} e^{-2\pi i mtk/N_0} e^{-2\pi i (u + gk)n/N} \\
    &= \frac{e^{-2\pi i un/N}}{\sqrt{N}} \sum_{k=0}^{N_0-1} e^{-2\pi i (mt+n)k/N_0},
\end{align*}
and the last sum is $N_0$ if $N_0\mid mt+n$ and $0$ otherwise.
\end{proof}

\begin{proposition}
    \label{prop:a-general-valid}
    The functions $b$ and $\widehat b$ are nonnegative and vanish at $1\le|n|<\kappa$, and
    $b(q)>0$. Consequently
    \begin{align}
        \widehat{a} &= a, \label{eqn:a-fourier} \\
        a(m) &\ge 0 \text{ for all } 0 \le |m| \le q, \label{eqn:a-nonneg} \\
        a(m) &=0 \text{ for all } 1 \le |m| \le \kappa - 1, \label{eqn:a-vanish} \\
        a(\pm q) &> 0. \label{eqn:a-end}
    \end{align}
\end{proposition}

\begin{proof}
    First, we will show that $b$ is nonnegative, $b(n) = 0$ for $1 \le |n| \le \kappa - 1$, and $b(q) > 0$.
    By Lemma~\ref{lem:bpt-polynomial} (2), $L(\cos\theta_k) \ge 0$ for all $k$.
    The factor $2(1 + B\cos\theta_k)$ in $U(\theta)$ is nonnegative, and $\theta_k + \pi/N_0 = \pi(1 - 2tk)/N_0$ is an odd multiple of $\pi/N_0$, so $\cos(\theta_k + \pi/N_0) \le \cos(\pi/N_0) = A$.
    Hence all the terms of \eqref{eqn:b-general} are nonnegative.

    Let $1 \le |n| < \kappa$.
    Then $b(n) = 0$ unless $n \equiv 0 \pmod{g}$ or $n \equiv \pm r \pmod{g}$.
    If $g \mid n$, write $n = gk$ with $1 \le |k| < \kappa_0$, then $L(\cos\theta_k) = 0$ by Lemma~\ref{lem:bpt-polynomial} (1).
    If $n = r + gk$, $|n| < \kappa$ and $0 \le r < g$ give $-\kappa_0 \le k \le \kappa_0 - 1$.
    When $k \ne 0, -\kappa_0$, $L(\cos\theta_k) = 0$ by Lemma~\ref{lem:bpt-polynomial} (1) again. When $k = 0$, and by \eqref{eqn:t-mod-inv} when $k = -\kappa_0$, we have $\theta_k + \pi/N_0 \equiv \pm\pi/N_0 \pmod{2\pi}$, so the factor $A - \cos(\theta_k + \pi/N_0)$ vanishes.
    The case $n \equiv -r \pmod{g}$ follows similarly.

    At last, $q = r + gk'$ for $k' = (N_0 - 1)/2$ and $\kappa_0 \le k' < N_0/2$, so $L(\cos\theta_{k'}) > 0$ by Lemma~\ref{lem:bpt-polynomial} (2).
    Since $k' \not\equiv 0, -\kappa_0 \pmod{N_0}$, $\theta_{k'} + \pi/N_0 \not\equiv \pm\pi/N_0 \pmod{2\pi}$ and $A - \cos(\theta_{k'} + \pi/N_0) > 0$, hence $b(q) > 0$.

    Now, we claim the same for $\what{b}$ (except for $\what{b}(q) > 0$).
    Both $U$ and $R$ are trigonometric polynomials of degree at most $\kappa_0$, and by Lemma~\ref{lem:bpt-polynomial} (3), we can write $U(\theta) = \sum_{|m| \le \kappa_0} U_m e^{im\theta}$ and $R(\theta) = \sum_{|m| \le \kappa_0} R_m e^{im\theta}$ with
    \[
        U_m = 2 \mu_m + B(\mu_{m-1} + \mu_{m+1}), \quad R_m = A\mu_m - \frac{1}{2} (e^{i\delta} \mu_{m-1} + e^{-i\delta} \mu_{m+1})
    \]
    where $\delta = \pi/N_0$ and $\mu_m = 0$ for $|m| \ge \kappa_0$. 
    Applying Lemma~\ref{lem:class-lift} to each term gives the following explicit formula of $\what{b}$. Here $N_0 \mid mt + n$ if and only if $m \equiv \kappa_0 n \pmod{N_0}$ by \eqref{eqn:t-mod-inv}, and the transform of the third term is the complex conjugate of that of the second.
    \begin{equation}
        \label{eqn:b-fourier-general}
        \frac{\sqrt{N}}{N_0} \what{b}(n) = \sum_{\substack{|m| \le \kappa_0 \\ m \equiv \kappa_0 n \ (\mathrm{mod}\ N_0)}} \left[(2 + 2A\cos\phi_n)\mu_m + (B - \cos(\phi_n - \delta)) \mu_{m-1} + (B - \cos(\phi_n + \delta)) \mu_{m+1}\right]
    \end{equation}
    Here $\phi_n = 2\pi r n/N$.
    All the cosine factors are nonnegative; $2 + 2A \cos\phi_n \ge 2 - 2A > 0$, and $\phi_n \pm \delta = \pi(2rn \pm g)/N$ is an odd multiple of $\pi/N$, so $\cos(\phi_n \pm \delta) \le B$. Hence $\what{b} \ge 0$.

    Now, take $1 \le n < \kappa$.
    If $n \ge 2$, $\kappa_0 < \kappa_0 n \le \kappa_0 (\kappa - 1) < N_0 - \kappa_0$, so $0 < |m - \kappa_0 n| < N_0$ for $|m| \le \kappa_0$ and the sum \eqref{eqn:b-fourier-general} is empty.
    For $n = 1$, only $m = \kappa_0$ contributes to the sum, which also vanishes since $\mu_{\kappa_0} = \mu_{\kappa_0 + 1} = 0$ and $\cos(\phi_1 - \delta) = \cos(\pi(2r - g)/N) = \cos(-\pi/N) = B$.
    Hence $\what{b}(n) = 0$.

    Finally, $b$ is even and $\what{\what{b}} = b$ by Proposition~\ref{prop:dft-basic} (2), which gives \eqref{eqn:a-fourier}. Now \eqref{eqn:a-nonneg}, \eqref{eqn:a-vanish}, \eqref{eqn:a-end} follow from the properties of $b$ and $\what{b}$.
\end{proof}

\begin{remark}
    \label{rem:theta-number}
    We briefly explain the results of \cite{Bachoc2013} and how they enter the above proof.
    For a graph $G = (V,E)$, the Lov\'asz theta number, which was first introduced in \cite{Lovasz1979}, can be formulated as a semidefinite program (SDP) \cite[Theorem 4]{Lovasz1979}:
    \begin{equation}
        \label{eqn:theta-sdp}
        \vartheta(G) = \max\left\{\sum_{(x,y) \in V^2} X(x,y) : X \in \bR^{V \times V}, \, X \succeq 0,\, \sum_{x \in V} X(x,x) = 1, \, X(x,y) = 0 \,\forall (x,y) \in E  \right\}.
    \end{equation}
    Here $X \succeq 0$ means that $X$ is symmetric and positive semidefinite.
    It provides an approximation of the clique number $\omega(G)$ and the chromatic number $\chi(G)$ via the sandwich theorem $\omega(G) \le \vartheta(\overline{G}) \le \chi(G)$ (here $\overline{G}$ is the complement graph of $G$), and it is computable in polynomial time.

    Explicit formulae for the theta number are known for few families.
    For example, the theta numbers of the cycles and Kneser graphs are computed in \cite{Lovasz1979}.
    In \cite{Bachoc2013}, the authors give an explicit formula for the theta number of the \emph{circular complete graph} $K_{k/d}$ (for $k \ge 2d$), whose vertices are $\{0,1,\dots, k-1\}$ and two vertices $i, j$ are connected by an edge if $d \le |i-j| \le k-d$.
    It is known that the theta number of $K_{k/d}$ and its complement $\overline{K_{k/d}}$ (which is isomorphic to the power of the cycle graph $C_{k}^{d-1}$) are related by $\vartheta(K_{k/d})\vartheta(\overline{K_{k/d}}) = k$~\cite[Theorem 8]{Lovasz1979}.
    By identifying the vertices of $\overline{K_{k/d}}$ with $\bZ/k\bZ$ and considering the action of this group on $\overline{K_{k/d}}$, one can reduce the SDP for $\overline{K_{k/d}}$ to a linear program (LP) \cite[Proposition 3.1]{Bachoc2013}: for $k_0 := \lfloor k/2\rfloor$, we have
    \begin{align}
        \vartheta(\overline{K_{k/d}}) &= \max\left\{kf_0 : f_j \ge 0, \,\sum_{j=0}^{k_0} f_j = 1, \,  \sum_{j=0}^{k_0} f_j \cos\left(\frac{2j\ell \pi}{k} \right) = 0,\,1\le \ell \le d - 1\right\} \label{eqn:LP} \\
        &= \min\left\{kg_0 : \sum_{\ell=0}^{d-1} g_\ell \ge 1,\, \sum_{\ell=0}^{d-1} g_\ell \cos\left(\frac{2\ell j \pi}{k}\right) \ge 0,\, 1 \le j \le k_0\right\}. \label{eqn:LP-dual}
    \end{align}
    Note that \eqref{eqn:LP-dual} is the dual formulation of \eqref{eqn:LP}.
    They constructed an optimal solution for \eqref{eqn:LP-dual} as the Chebyshev coefficients of the Lagrange polynomial \eqref{eqn:BPT-Lpoly}.

    Now assume $g = \gcd(N, \kappa) = 1$.
    In terms of the even function $w(n) = \sum_{j=0}^{q} f_j \cos(2\pi jn/N)$, \eqref{eqn:LP} for $(k,d) = (N,\kappa)$ maximizes $Nf_0 = \sqrt{N}\what{w}(0) = \sum_{-q \le n \le q} w(n)$ subject to $\what{w} \ge 0$, $w(0) = 1$, and $w(n) = 0$ for $1 \le |n| \le \kappa - 1$.
    As mentioned in \cite[Section 3.2]{Bachoc2013}, if $\kappa \mid N$, the optimal solution would be the indicator function of the subgroup $\kappa \bZ/N\bZ$, whose Fourier transform is supported on the multiples of $N/\kappa$.
    The optimal solution $f^*$ of \eqref{eqn:LP} in loc. cit. replaces it: $f^*_j = \lambda_\ell$ if $j \equiv \pm \ell t \pmod{N}$ for some $0 \le \ell \le \kappa - 1$ and $f^*_j = 0$ otherwise, where $L = \sum_{\ell=0}^{\kappa-1} \lambda_\ell T_\ell$ \cite[Definition 3.3, Lemma 3.6]{Bachoc2013}.
    The corresponding function is $b_1(n) = \sum_{\ell=0}^{\kappa-1} \lambda_\ell \cos(2\pi \ell tn/N) = L(\cos(2\pi tn/N))$, and $\what{b}_1$ is supported at $0$ and at the integers $\pm\lfloor jN/\kappa \rfloor$ modulo $N$, for $1\le j<\kappa$.
    Our $b$ is a positive multiple of $b_1$, and $a = b + \what{b}$ has the required properties: $b_1 \ge 0$ \cite[eq. (14)]{Bachoc2013}, $\what{b}_1 \ge 0$ since $\lambda_\ell \ge 0$ \cite[Lemma 3.7]{Bachoc2013}, $\what{b}_1(n) = 0$ for $1 \le |n| \le \kappa - 1$ since $\lfloor N/\kappa \rfloor \ge \kappa$, and $b_1(q) > 0$ by Lemma~\ref{lem:bpt-polynomial} (2).

    For $g > 1$, one can start with the construction on $\bZ/N_0 \bZ$ with cutoff $\kappa_0$, and lift it to a function on $\bZ/N\bZ$ under the isomorphism $g\bZ/N\bZ \simeq \bZ/N_0 \bZ$, which gives the function $n \mapsto \mathbf{1}_{g\mid n} L(\cos\theta_{n/g})$ with desired cutoff $\kappa = g\kappa_0$.
    However, it vanishes at $n = \pm q$, since $q \equiv r \not\equiv 0\pmod{g}$, and so does its Fourier transform when $\kappa_0$ is odd.
    The second and third terms of \eqref{eqn:b-general} with $\mathbf{1}_{g \mid n\pm r}$ fix this, and this idea comes from the earlier construction of summation formula for the square case (see Section \ref{sec:ai} and Proposition \ref{prop:square-certificate}).
\end{remark}

\begin{proof}[Proof of Theorem~\ref{thm:summation-neg-one-general}]
    By Proposition~\ref{prop:a-general-valid}, $a=b+\widehat b$ is self-Fourier and nonnegative,
    and $a(q)>0$.
    Hence $a(0)=\widehat a(0)=N^{-1/2}\sum_m a(m)\ge N^{-1/2}a(q)>0$.
    Now, applying Proposition~\ref{prop:dft-basic} (1) to $f$ and $a / a(0)$ proves Theorem~\ref{thm:summation-neg-one-general}.
\end{proof}

\begin{proof}[Proof of Theorem~\ref{thm:negdiscexact}]
    If $\rA_-^{\disc}(q)\le\kappa$, then Proposition~\ref{prop:eigen-reduction}
    would give a real even $f$ with $\widehat f=-f$, $f(0)\ge0$, $f(m)\ge0$ for $\kappa\le m\le q$, and $f(q)>0$. 
    Then the summation formula yields
    \[
    0=f(0)+2\sum_{m=\kappa}^{q} a(m)f(m).
    \]
    Every summand is nonnegative, and the term $a(q)f(q)$ is positive, hence we have a contradiction.
    Thus $\rA_-^{\disc}(q)\ge\kappa+1$.
    Combined with Proposition~\ref{prop:neg-upper}, we get $\rA_{-}^{\disc}(q) = \kappa + 1$.
\end{proof}

\appendix
\section{AI Statement}
\label{sec:ai}

In this section, we describe how AI (\texttt{ChatGPT Astra 6/6.2} and \texttt{Claude Opus 5.5/Fable 5.2}) are used in this work.
In short, the author had rough ideas on how to approach the problems, and AI (mostly \texttt{ChatGPT}) were used to fill in the technical details and initial gaps.
AI (mostly \texttt{Claude}) is also used to formalize the proofs in Lean, review the author's initial write-up, polish sentences, and find literature.
See Section \ref{sec:formalization} for details on formalization.

\subsection{Limit of discrete sign uncertainty principle}

The author had an idea to prove one half of Theorem~\ref{thm:limit}, i.e. $\limsup_{q \to \infty} \rA_s^{\disc}(q) / \sqrt{2q + 1} \le \rA_s(1)$, motivated by Li's discrete reduction of the dual linear programming bound for sphere packing \cite{Li2025}, and the actual proof was found by prompting the idea to \texttt{ChatGPT}.
Li restricts a function to the integer lattice and then periodizes the resulting sequence. Our map $D_N$ samples at spacing $N^{-1/2}$ and periodizes modulo $N$.

Before proving the other half of the inequality, author performed numerical experiments comparing discretizations of admissible functions for $\rA_s(1)$ (obtained via optimizing functions of the form $p(2\pi x) e^{-\pi x^2}$ for a polynomial $p$), and the actual discrete admissible functions for various $q$ and their behavior as $q \to \infty$.
The experiments convinced the author that one can approximate $h$ from $D_N h$ as $N \to \infty$, by the step function construction $S_N f = S_N (D_N h)$.
The idea was prompted again to \texttt{ChatGPT} and a rigorous proof was returned, where it constructs an admissible Schwartz function by using a mollifier argument.
Then the author used \texttt{Claude} to formalize the proof in Lean, and the process simplified the proof; the current proof is the ``informalization'' of this simplified proof.

\subsection{Discrete summation formula and exact uncertainty principle constants}

For Theorem~\ref{thm:negdiscexact}, the author knew that the lower bound would follow from a suitable summation formula with desired sign properties, analogous to the 
summation formulae from theta functions or the Eisenstein series $E_6$ that are used to prove lower bounds of known sign uncertainty constants.
{In the discrete setup, this is the problem of finding an even self-Fourier function $a : \bZ/\ell^2 \bZ \to \bR$, i.e. with $\what{a} = a$ (the hyperplane orthogonal to such an $a$ contains every even function $f$ with $\what{f} = -f$), which vanishes on $0 < |m| < k_\ell$, has nonnegative values for $k_\ell \le |m| \le (\ell^2 - 1)/2$ and is strictly positive at the end points $\pm(\ell^2-1)/2$; this would imply $\rA_{-}^{\disc}((\ell^2 - 1)/2) \ge k_\ell + 1$.}
Thus we had to find $a$ with $k_\ell = \ell - 1$, and the author prompted \texttt{ChatGPT} to experiment with small $\ell$'s and find a pattern to give a construction of $a$ which is uniform in $\ell$, and it found the following construction:

\begin{proposition}
\label{prop:square-certificate}
Let $\ell \ge 3$ be an odd integer, $A = \cos (\pi/\ell), B = \cos (\pi/\ell^2)$, and $v_r(n) = \mathbf{1}_{n \equiv r \bmod{\ell}}$.
Define $a : \bZ/\ell^2\bZ \to \bR$ as
\begin{equation}
    a(n) = 2(A + B) v_0(n) + B(v_1(n) + v_{-1}(n) + 2\cos(2\pi n / \ell^2) v_0(n)) + u(n) + \what{u}(n)
\end{equation}
where $u : \bZ/\ell^2 \bZ \to \bR$ is given by
\begin{align}
    u(n) = v_{(\ell-1)/2}(n) (A - \cos(\pi(2n+1)/\ell^2)) + v_{-(\ell-1)/2}(n) (A - \cos(\pi(2n-1)/\ell^2)).
\end{align}
Then $\what{a} = a$, $a(n)$ is nonnegative, vanishes for $1 \le n \le \ell - 2$, and $a((\ell^2 - 1)/2) > 0$.
\end{proposition}
It can be proved by expressing $a(n)$ as a linear combination of $v_r(n)$ for $r = 0, \pm 1, \pm (\ell - 1)/2$.
This construction is enough to prove Conjecture 3.7 of \cite{GoncalvesOliveiraRamos2023}.

By using the same idea, one can numerically verify values of other $\rA_{s}^{\disc}(q)$ by constructing functions on $\bZ/(2q+1)\bZ$ that give matching upper and lower bounds.
Numerical experiments (performed by \texttt{ChatGPT}) suggested that $\rA_{-}^{\disc}(q) = \lceil \sqrt{2q+1}\rceil$ for all $q \ge 3$, even when $2q+1$ is not a square.
Then the author prompted \texttt{ChatGPT} to find a general summation formula that holds for all $q \ge 5$, suggesting to modify the previous construction for the square case.

The result was unexpected; it found that the polynomial constructed in \cite{Bachoc2013} can be used, which was initially used to give an explicit formula for theta numbers of circular complete graphs.
As we saw in Section~\ref{sec:discrete-summation-formula} and Remark~\ref{rem:theta-number}, the case $g = \gcd(N, \kappa) = 1$ is almost immediately constructed from the polynomial, while the case $g > 1$ starts with a function on $\bZ/N_0 \bZ$, then lifts it to $\bZ /N\bZ$ and modifies it by using an idea that comes from the construction above for the case when $N$ is a square.
Later, with the help of \texttt{Claude}, the author found that the connection between the Lov\'asz theta number and optimization problems in coding theory and geometric packing was already discussed in several works, including \cite{Bachoc2009measchromatic,Dostert2021,Cohn2021rescale,Filho2026}.

\section{Formalization}
\label{sec:formalization}

All the main results in this manuscript (including Theorems~\ref{thm:limit},~\ref{thm:negdiscexact} and~\ref{thm:summation-neg-one-general}) are formalized in Lean 4 using \texttt{Claude}, where the Lean code can be found in the GitHub repository
\begin{center}
\url{\leanrepourl}
\end{center}
The code shown below is taken from commit \leancommit, which builds with Lean~\leanversion\ and \texttt{mathlib}~\mathlibversion.
The author checked all the formal proofs manually and made sure that the arguments of the informal and formal proofs correspond to each other. When the two proofs deviated during formalization, we updated the informal proof to match the formal proof, or vice versa.\footnote{There is one small difference between the informal and formal proofs of Proposition~\ref{prop:lim-lowerbound}. The formalization writes the Fourier transforms of the real even functions $F_0$ and $\phi$ as cosine transforms $\int_{\bR} f(x)\cos(2\pi xy) \dd x$ (\leandecl{cosTransform}), which agree with \eqref{eqn:def-fourier} for even integrable $f$ (\leandecl{fourierC_eq_cosTransform}) and make it easier to work with real-valued functions.}

The class $\scA_s(1)$ and the constant $\rA_s(1)$ of \eqref{eqn:def-Ad} are formalized as follows, with the last sign change radius $r(f)$ of \eqref{eqn:rf}, eventual nonnegativity, and the real part of the Fourier transform \eqref{eqn:def-fourier} of a real function.

\leansnippet{sign-radius,eventually-nonneg,fourier-re,admissible,sign-const}

The discrete Fourier transform \eqref{eqn:dft}, the class $\scA_s^{\disc}(q)$ of \eqref{eqn:defAdiscsp}, the condition $k_s(f) \le k$ of \eqref{eqn:def-disc-last-sign-change}, and the constant $\rA_s^{\disc}(q)$ of \eqref{eqn:def-disc-sup-const} are formalized as follows. Here \texttt{ZMod.dft} is the discrete Fourier transform of \texttt{mathlib}, which has no factor $N^{-1/2}$.
The infimum of an empty set of natural numbers is $0$ in Lean, so \leandecl{discConst} is $0$ when the class $\scA_s^{\disc}(q)$ is empty, where we set $+\infty$. This does not affect the theorems below: the class is nonempty for all sufficiently large $q$ by the proof of Proposition~\ref{prop:lim-upperbound}, and for $s = -1$ and all $q \ge 3$ by Proposition~\ref{prop:neg-upper}.

\leansnippet{udft,disc-admissible,tail-nonneg,feasible,disc-const}

Theorems~\ref{thm:limit},~\ref{thm:negdiscexact}, and~\ref{thm:summation-neg-one-general} are formalized as follows.
\leansnippet{limit,negdiscexact,summation-formula}
These rely only on the three standard axioms of Lean.
The one-dimensional analytic inputs and the polynomial positivity results used in these three proofs are also formalized.
More precisely, the proofs rest on the following results from the literature.
\begin{itemize}
    \item For $s = +1$, the proof of Proposition~\ref{prop:strict-sup} uses \cite[(2.14)]{GoncalvesOliveiraRamos2021}: for every $R > \rA_{+}(1)$ there is a Schwartz function $h \in \scA_{+}(1)$ with $\what{h} = h$, $h(0) < 0$ and $r(h) < R$. This is \leandecl{strictOriginApproximation}.
    Its proof follows \cite[\S2]{GoncalvesOliveiraRamos2021}: Step 1 of \S2.1 there is \leandecl{exists_neg_near_origin}, and Proposition 3 and Lemma 4 of \S2.2 are \leandecl{strict_origin_schwartz}. It also needs two results of \cite{GoncalvesOliveiraSteinerberger2017}: the existence of a minimizer for $\rA_{+}(1)$ \cite[Theorem 3]{GoncalvesOliveiraSteinerberger2017}, formalized as \leandecl{exists_minimizer}, and an upper bound for $\rA_{+}(1)$ \cite[Theorem 2]{GoncalvesOliveiraSteinerberger2017}, which we formalize in the form $\rA_{+}(1) \le 0.595$ (\leandecl{signConst_one_le}).
    \item For $s = -1$, the proof of Proposition~\ref{prop:strict-sup} uses $\rA_{-}(1) \ge 1$. The formalization proves $\rA_{-}(1) = 1$ (\leandecl{signConst_neg_one}) by a Poisson summation argument.
    \item Lemma~\ref{lem:bpt-polynomial} (2) and (3) are results of \cite{Bachoc2013}. They are formalized as \leandecl{cosPoly_nonneg} and \leandecl{mu_nonneg}, following the proofs of \cite[(14) and Lemma~3.7]{Bachoc2013}.
\end{itemize}

The proof of Proposition~\ref{prop:square-certificate} (which is omitted above) is also formalized as \leandecl{not_feasible_square}.
Together with Proposition~\ref{prop:neg-upper}, they give $\rA_{-}^{\disc}((\ell^2 - 1)/2) = \ell$ for every odd $\ell \ge 3$ (\leandecl{discConst_neg_sq_sub_one_div_two}), which is Conjecture 3.7 of \cite{GoncalvesOliveiraRamos2023}.

\bibliographystyle{plain}
\bibliography{discrete-sign-uncertainty}

\begin{thebibliography}{10}

\bibitem{Bachoc2009measchromatic}
Christine Bachoc, Gabriele Nebe, Fernando~M{\'a}rio de~Oliveira~Filho, and
  Frank Vallentin.
\newblock Lower bounds for measurable chromatic numbers.
\newblock {\em Geometric and Functional Analysis}, 19(3):645--661, 2009.

\bibitem{Bachoc2013}
Christine Bachoc, Arnaud P{\^e}cher, and Alain Thi{\'e}ry.
\newblock On the theta number of powers of cycle graphs.
\newblock {\em Combinatorica}, 33(3):297--317, 2013.

\bibitem{Bourgain2010}
Jean Bourgain, Laurent Clozel, and Jean-Pierre Kahane.
\newblock {Principe d'Heisenberg et fonctions positives}.
\newblock {\em Annales de l'Institut Fourier}, 60(4):1215--1232, 2010.

\bibitem{CohnGoncalves2019}
Henry Cohn and Felipe Gon{\c{c}}alves.
\newblock An optimal uncertainty principle in twelve dimensions via modular
  forms.
\newblock {\em Inventiones mathematicae}, 217(3):799--831, 2019.

\bibitem{Cohn2021rescale}
Henry Cohn and Andrew Salmon.
\newblock Sphere packing bounds via rescaling.
\newblock {\em arXiv preprint arXiv:2108.10936}, 2021.

\bibitem{Filho2026}
Fernando~M\'{a}rio de~Oliveira~Filho, Andreas Spomer, and Frank Vallentin.
\newblock Bounding the density of spherical polygon packings.
\newblock 2026.

\bibitem{Dostert2021}
Maria Dostert, David De~Laat, and Philippe Moustrou.
\newblock Exact semidefinite programming bounds for packing problems.
\newblock {\em SIAM Journal on Optimization}, 31(2):1433--1458, 2021.

\bibitem{GoncalvesOliveiraRamos2021}
Felipe Gon{\c{c}}alves, Diogo {Oliveira e Silva}, and Jo{\~a}o P.~G. Ramos.
\newblock On regularity and mass concentration phenomena for the sign
  uncertainty principle.
\newblock {\em Journal of Geometric Analysis}, 31:6080--6101, 2021.

\bibitem{GoncalvesOliveiraRamos2023}
Felipe Gon{\c{c}}alves, Diogo {Oliveira e Silva}, and Jo{\~a}o~Pedro Ramos.
\newblock New sign uncertainty principles.
\newblock {\em Discrete Analysis}, 2023.
\newblock Paper No. 9, 46 pp.

\bibitem{GoncalvesOliveiraSteinerberger2017}
Felipe Gon{\c{c}}alves, Diogo {Oliveira e Silva}, and Stefan Steinerberger.
\newblock Hermite polynomials, linear flows on the torus, and an uncertainty
  principle for roots.
\newblock {\em Journal of Mathematical Analysis and Applications},
  451(2):678--711, 2017.

\bibitem{Grafakos2014}
Loukas Grafakos.
\newblock {\em Classical Fourier Analysis}, volume 249 of {\em Graduate Texts
  in Mathematics}.
\newblock Springer, 3rd edition, 2014.

\bibitem{Li2025}
Rupert Li.
\newblock Dual linear programming bounds for sphere packing via discrete
  reductions.
\newblock {\em Advances in Mathematics}, 460:110043, 2025.

\bibitem{Lovasz1979}
L{\'a}szl{\'o} Lov{\'a}sz.
\newblock On the shannon capacity of a graph.
\newblock {\em IEEE Transactions on Information theory}, 25(1):1--7, 1979.

\bibitem{SteinShakarchi2003}
Elias~M. Stein and Rami Shakarchi.
\newblock {\em Fourier Analysis: An Introduction}, volume~1 of {\em Princeton
  Lectures in Analysis}.
\newblock Princeton University Press, 2003.

\end{thebibliography}
\end{document}